\documentclass[11pt,a4paper]{article}
\usepackage[margin=3cm,footskip=30pt]{geometry}
\usepackage[T1]{fontenc}
\usepackage{lmodern}
\usepackage{amsmath,amsthm,amssymb,mathtools}
\usepackage{microtype}
\usepackage{indentfirst,enumitem,needspace,etoolbox}
\usepackage{tikz}
\usepackage{hyperref}
\usepackage{bookmark}
\usepackage[all]{hypcap}
\hypersetup{
  colorlinks=true,linkcolor=blue,citecolor=red,urlcolor=blue,
  bookmarksnumbered=true
}

\makeatletter
\renewcommand{\section}{\@startsection{section}{1}{\z@}%
  {2.46ex plus .6ex minus .2ex}{1.2ex plus .2ex}%
  {\normalfont\large\bfseries\centering}}
\renewcommand{\subsection}{\@startsection{subsection}{2}{\z@}%
  {2ex plus .5ex minus .2ex}{.8ex plus .2ex}%
  {\normalfont\normalsize\bfseries}}
\makeatother
\renewenvironment{abstract}{%
  \vspace{-6pt}%
  \begin{center}\normalfont\bfseries\abstractname\vspace{-5pt}\end{center}%
  \begin{list}{}{%
    \setlength{\leftmargin}{36pt}\setlength{\rightmargin}{36pt}%
    \setlength{\listparindent}{1.5em}\setlength{\itemindent}{1.5em}%
    \setlength{\parsep}{0pt}\setlength{\topsep}{0pt}}%
  \item\relax\normalfont
}{\end{list}\vspace{3.2pt}}

\theoremstyle{plain}
\newtheorem{theorem}{Theorem}[section]
\newtheorem{lemma}[theorem]{Lemma}

\newtheorem{corollary}[theorem]{Corollary}

\theoremstyle{definition}

\theoremstyle{remark}

\newenvironment{theoremproof}[1]
  {\begin{proof}[\textbf{Proof of Theorem~\ref{#1}}]}{\end{proof}}

\setlist[enumerate,1]{wide=17pt,nosep,label=(\roman*),ref=\roman*,
  font=\normalfont,labelsep=.333em}
\newcommand{\partref}[1]{\textup{(\ref{#1})}}
\apptocmd{\thebibliography}{%
  \setlength{\itemsep}{1pt plus .5pt minus .7pt}%
  \setlength{\parsep}{0pt}\setlength{\parskip}{0pt}}{}{}

\DeclareMathOperator{\End}{End}
\newcommand{\calR}{\mathcal R}
\newcommand{\hd}[1]{\par\smallskip\noindent\textbf{#1.}\enspace}
\newcommand{\papertitle}{Path partitions of regular graphs via fixed-endpoint rotations}
\hypersetup{pdftitle={\papertitle},pdfauthor={Yunshu Gao}}
\title{Path partitions of regular graphs\\via fixed-endpoint rotations}
\author{Gengtao Liu, Yunshu Gao\thanks{\protect\hypertarget{author-address}{}School of Mathematics and Statistics, Ningxia
University, Yinchuan 750021, China.\newline E-mail:
\href{mailto:gysh2004@gmail.com}{\texttt{gysh2004@gmail.com}}.}}
\date{}
\makeatletter
\renewcommand{\@maketitle}{%
  \begin{center}
    {\LARGE\@title\par}\vspace{16pt}
    {\large
      \renewcommand{\@makefnmark}{\rlap{\textsuperscript{%
        \normalfont\hyperlink{author-address}{\@thefnmark}}}}%
      \@author\par}
  \end{center}\vskip .8em}
\makeatother
\begin{document}
\maketitle

\begin{abstract}
Let $\mu(G)$ be the minimum number of vertex-disjoint paths covering
$V(G)$. We prove the conjecture of Magnant and Martin that
$\mu(G)\le n/(d+1)$ for every $d$-regular graph $G$ on $n$ vertices.
Equality holds if and only if every component of $G$ is complete.

A \emph{linear forest} is a forest whose components are paths.
Let $F$ be a spanning linear forest of $G$ with $\mu(G)$ paths.
The multiset of ends records both ends of each path, counting each
isolated vertex of $F$ twice. If we fix one end at $v$, then $v$
must remain an end of some path after each rotation. If we fix both
ends at $v$, then $v$ must remain isolated in the forest.
All other ends are \emph{free}. A \emph{rotation} moves a free end from
$x$ to $y$ by replacing a forest edge $uy$ with $ux\in E(G)$, provided
that deleting $uy$ leaves $u$ and $x$ in distinct components of the forest.
We prove that if $\ell$ ends are free, at least $(d+1)\ell/2$ distinct
vertices can each be made a free end by rotations of $F$.
\end{abstract}

\section{Introduction}\label{sec:intro}

Let $G$ be a finite simple graph with vertex set $V(G)$ and edge set $E(G)$.
Let $N_G(v)$ be the set of neighbours of $v$, $N_G[v]=N_G(v)\cup\{v\}$ its
closed neighbourhood and $d_G(v)=|N_G(v)|$ its degree. If $d_G(v)=d$
for all $v\in V(G)$, then $G$ is $d$-regular.

A \emph{path partition} of $G$ consists of vertex-disjoint paths covering
$V(G)$. We allow paths of one vertex. The \emph{path partition number}
$\mu(G)$ is the minimum number of paths in such a partition.

Magnant and Martin~\cite{MM} conjectured that $\mu(G)\le n/(d+1)$ for
every $d$-regular graph $G$ on $n$ vertices. Montgomery, M\"uyesser,
Pokrovskiy and Sudakov~\cite{MMPS} asked for a partition into exactly $\lfloor n/(d+1)\rfloor$
paths in Conjecture~1.3. The two forms are equivalent since a partition
into fewer paths has an edge whose deletion gives one more path.

Magnant and Martin~\cite{MM} proved the conjecture for $d\le5$ and
Feige and Fuchs~\cite{FF} for $d=6$. For fixed $\alpha>0$ and sufficiently large $n$, Gruslys and Letzter~\cite{GL}
partitioned $V(G)$ into at most $\lfloor n/(d+1)\rfloor$ cycles if $d\ge\alpha n$.
For fixed $\varepsilon>0$ and sufficiently large $d$, Montgomery et al.~\cite{MMPS} found
at most $\lfloor n/(d+1)\rfloor$ vertex-disjoint paths covering at least
$(1-\varepsilon)n$ vertices. Christoph et al.~\cite{CD} proved $\mu(G)\le2n/(d+1)$
and settled the conjecture for regular bipartite graphs.
For sufficiently large odd $d$, the conjecture also follows by averaging
the edge counts of the $(d+1)/2$ linear forests in a decomposition of
$E(G)$ guaranteed by Chen, Folz and Shan~\cite[Theorem~1.2]{CFS}.
We prove the conjecture of Magnant and Martin~\cite{MM}.

\begin{theorem}\label{main}
Let $G$ be a $d$-regular graph on $n$ vertices, where $d\ge0$. Then
\[
 \mu(G)\le \left\lfloor\frac{n}{d+1}\right\rfloor.
\]
\end{theorem}

We also determine when equality holds in $\mu(G)\le n/(d+1)$.

\begin{corollary}\label{equality}
Let $G$ be a $d$-regular graph on $n$ vertices. Then $(d+1)\mu(G)=n$
if and only if each component of $G$ is isomorphic to the complete graph $K_{d+1}$.
\end{corollary}

For the $4$-cycle $C_4$, we have $\mu(C_4)=1=\lfloor4/3\rfloor$, but $3\mu(C_4)<4$.

\section{Rotations of a minimum linear forest}\label{sec:rot}

We count the vertices that can be ends in partitions into $\mu(G)$ paths.
A \emph{linear forest} is a forest whose components are paths. A \emph{minimum
linear forest} of $G$ is a linear forest $H$ on $V(G)$ with $E(H)\subseteq E(G)$ and $\mu(G)$
components, called the paths of $H$. No edge of $G$ joins ends of distinct
paths of $H$, since adding it would reduce the number of paths.

A \emph{multiset} $M$ assigns each $v\in V(G)$ a nonnegative integer
$M(v)$, its multiplicity. Let $|M|=\sum_{v\in V(G)}M(v)$. We call $X$
a \emph{submultiset} of $M$, written $X\subseteq M$, if $X(v)\le M(v)$ for
every $v$. A set counts each member once.

The \emph{multiset of ends} $\End(H)$ records both ends of each path of $H$.
We count $v$ twice if $v$ is isolated in $H$, once if $d_H(v)=1$ and
zero times if $d_H(v)=2$, that is, if $v$ is internal on its path. Thus $\End(H)(v)=2-d_H(v)$ and $|\End(H)|=2\mu(G)$.

\begin{figure}[ht]
\centering
\begin{tikzpicture}[line width=.65pt,vertex/.style={circle,draw,fill=white,inner sep=0pt,minimum size=4.5pt},
 every node/.style={font=\small}]
\draw (0,0)--(1.50,0);
\foreach \h in {0,6.1}{
 \begin{scope}[xshift=\h cm]
 \coordinate (x) at (0,0);
 \coordinate (y) at (1.50,0);
 \coordinate (u) at (3,0);
 \draw (u)--(4.50,0);
 \draw[dashed] (y)--(u);
 \draw[blue!65!black,line width=.9pt] (x) .. controls +(.55,.85) and +(-.55,.85) .. (u);
 \node[vertex,label=below:$z$] at (4.50,0) {};
 \node[vertex,label=below:$x$] at (x) {};
 \node[vertex,label=below:$u$] at (u) {};
 \node[vertex,label=below:$y$] at (y) {};
 \end{scope}
}
\end{tikzpicture}
\caption{Replacing the dashed edge $uy$ by the curved edge $ux$ changes
$xyuz$ to $yxuz$ on the left. On the right, $H$ consists of $x$ and $yuz$,
and $H'$ consists of $y$ and $xuz$.}
\label{fig:rotation}
\end{figure}
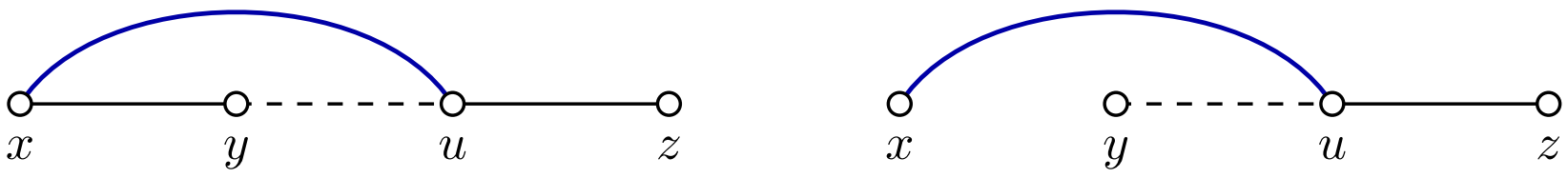

Let $x$ be an end of a path $P$ of $H$ and $u\in N_G(x)$. A \emph{rotation}
from $x$ about $u$ deletes an edge $uy$ of $H$ and adds $ux$, where
$u$ and $x$ lie in distinct components of $H-uy$ (Figure~\ref{fig:rotation}).
Christoph et al.~\cite{CD} extended P\'osa's rotations~\cite{Posa} to linear forests.

If $u\in V(P)$, then $y$ is the neighbour of $u$ on the subpath of $P$
from $u$ to $x$. If $u$ lies on another path $Q$ of $H$, then $u$ is internal on $Q$
by minimality and $y$ may be either neighbour of $u$ on $Q$. In both cases
$ux$ joins ends of distinct paths of $H-uy$, so $H'=H-uy+ux$ is minimum.

To \emph{fix} $X\subseteq\End(H)$, we require at least $X(v)$ ends at
each $v$ after every rotation. The path containing $v$ may change.
The remaining $r_X^H(v)=2-d_H(v)-X(v)$ ends at $v$ are \emph{free}.
We call $v$ free if $r_X^H(v)>0$. Counting multiplicities gives $\ell=2\mu(G)-|X|$ free ends.

In Figure~\ref{fig:rotation} (right), $x$ is isolated in $H$. If $X=\{x\}$,
one end at $x$ is free and replacing $uy$ by $ux$ leaves $x$ as an end
of $xuz$. If $X(x)=2$, then $x$ must remain isolated.

With $X$ fixed, we rotate from $x$ only if $r_X^H(x)>0$. Then at least $X(x)$ ends
remain at $x$, so $X\subseteq\End(H')$. Let $\mathbf e_x$ be the function
equal to one at $x$ and zero elsewhere. Then
\begin{equation}\label{move}
 r_X^{H'}=r_X^H-\mathbf e_x+\mathbf e_y.
\end{equation}
We allow $y=x$, in which case $H'=H$. In either case $y$ is free in $H'$.
Since $u,y$ lie in distinct components of $H'-ux=H-uy$, rotating from
$y$ about $u$ recovers $H$.

For a minimum linear forest $F$ and $X\subseteq\End(F)$, let $\calR(F,X)$
consist of $F$ and all forests obtained from $F$ by successive rotations with $X$
fixed. A vertex is \emph{reachable} from $(F,X)$ if it is free in some
$H\in\calR(F,X)$. Let $C=C(F,X)$ be the set of reachable vertices.
Christoph et al.~\cite[Definition~2.2]{CD} call $C(F,X)$ a
\emph{rotation-component}. For $d$-regular $G$, they proved
$|C|\ge(d+1)\ell/4$~\cite[Lemma~2.3]{CD}. When $G$ is also bipartite, their
proof of Theorem~2.7 in~\cite{CD} gives $|C|\ge(d+1)\ell/2$ when
all free ends lie in one part. This also yields the latter bound for
arbitrary $X$ in the bipartite case. Indeed, for each part separately,
fix all free ends in the opposite part. Rotations preserve the part
of the moving end, so the two resulting reachable sets are disjoint
subsets of $C$ and the bounds add. We prove the same bound for all
regular graphs.

\begin{theorem}\label{reach}
Let $F$ be a minimum linear forest of a $d$-regular graph $G$ and let
$X\subseteq\End(F)$. If $\ell=2\mu(G)-|X|$, then
\[
 |C(F,X)|\ge (d+1)\ell/2.
\]
\end{theorem}

\hd{Proof sketch of Theorem~\ref{main}}
For a minimum linear forest $F$, take $X=\varnothing$. All $2\mu(G)$ ends
are free. Different forests may have different ends, but $C(F,X)$ counts
each vertex only once.
Thus Theorem~\ref{reach} gives $(d+1)\mu(G)\le |C(F,X)|\le n$.

\hd{Proof sketch of Theorem~\ref{reach}}
We induct on $\ell$. Christoph et al.~\cite{CD} fixed an end at a vertex of
maximum degree in the subgraph induced by $C$. For $\ell>0$, let
$Y$ be any set satisfying $C\subseteq Y\subseteq V(G)$ with $|N_F(b)\cap C|=1$ for all $b\in Y\setminus C$.
Choose $v\in C$ maximising $|N_G(v)\cap Y|$. Among the forests $H\in\calR(F,X)$
in which $v$ is free, choose one maximising the number $t$ of free ends
in $N_G[v]$. Add these $t$ ends to $X$ to form $X'$.

No vertex of $N_G[v]$ is in $C'=C(H,X')$. Otherwise, with only $X$ fixed,
$v$ would still be free and $N_G[v]$ would contain at least $t+1$ free ends
in some forest in $\calR(F,X)$. Induction gives $|C'|\ge(d+1)(\ell-t)/2$.
Some neighbours of $v$ may lie outside $C$, so this alone does not give
$|C\setminus C'|\ge(d+1)t/2$. We strengthen the induction
hypothesis by comparing the edges of $F$ and $G$ from $C$ to $V(G)\setminus Y$,
with weights $d/2$ and $1$, respectively.

\hd{Proof sketch of Corollary~\ref{equality}}
When $(d+1)\mu(G)=n$ and $X=\varnothing$, we have $C=V(G)$.
Take $Y=C$ and any $v\in C$ in the preceding argument.
All $t$ ends lie on the path $P$ of $H$ through $v$, so
$d+1\le |C\setminus C'|\le(d+1)t/2\le d+1$ by Theorem~\ref{reach}.
Thus $t=2$ and $C\setminus C'=N_G[v]$. With $X'$ fixed, the first
rotation changing $P$ would have to start at a free end of another
path and use a pivot on $P$. Since $G[V(P)]$ has a spanning path
ending at that pivot by Lemma~\ref{loss}, we could join the two paths,
contradicting minimality. We deduce that $N_G[p]=N_G[v]$ for all
$p\in V(P)$, then count edges between $C'$ and $N_G[v]$ to show
that $V(P)=N_G[v]$.

\section{Neighbours of reachable vertices}\label{sec:boundary}

In Sections~\ref{sec:boundary} and~\ref{sec:cuts}, let $F$ be a minimum
linear forest of $G$, $X\subseteq\End(F)$, $\ell=2\mu(G)-|X|$ and $C=C(F,X)$.
We first compare two choices of fixed ends. Let $H\in\calR(F,X)$.
Since rotations are reversible, $\calR(H,X)=\calR(F,X)$. For
$X\subseteq X'\subseteq\End(H)$, define $(X'-X)(x)=X'(x)-X(x)$. Then
\begin{equation}\label{identity}
 r_X^K=r_{X'}^K+(X'-X)\qquad\text{for every }K\in\calR(H,X').
\end{equation}
Every rotation from a free end with $X'$ fixed is also allowed with $X$
fixed. Hence $\calR(H,X')\subseteq\calR(F,X)$ and $C(H,X')\subseteq C$.

For $D\subseteq V(G)$, let $G[D]$ be the subgraph induced by $D$ and
$\bar D=V(G)\setminus D$. For a spanning subgraph $L$ of $G$ and $b\in V(G)$,
let $d_D(b)=|N_G(b)\cap D|$ and $f_D^L(b)=|N_L(b)\cap D|$.
For disjoint $A,B\subseteq V(G)$, write $A\mathbin{\dot\cup}B$ for their union
and $e_L(A,B)$ for the number of edges of $L$ joining $A$ to $B$.

To estimate $e_H(C,\bar C)$, we adapt the arguments of Christoph
et al.~\cite[Lemmas~2.4 and~2.5]{CD}.

\begin{lemma}\label{boundary}
Let $H\in\calR(F,X)$.
\begin{enumerate}
\item\label{pivot} If $x$ is free in $H$ and $u\in N_G(x)$, then $f_C^H(u)\ge1$.
If $x$ and $u$ lie on distinct paths of $H$, then $f_C^H(u)=2$.
\item\label{outside} For $b\notin C$, $f_C^H(b)$ is independent of $H$
and is positive if $d_C(b)>0$. If $f_C^H(b)=1$, then
\begin{equation}\label{one}
 \sum_{x\in N_G(b)}r_X^H(x)\le1.
\end{equation}
\end{enumerate}
\end{lemma}

\begin{proof}
To prove \partref{pivot}, we make a neighbour of $u$ in $H$ free.
Rotate from $x$ about $u$, replacing $uy$ by $ux$. By \eqref{move},
$y$ is now free, so $y\in N_H(u)\cap C$. If $x,u$ lie on distinct paths
of $H$, either neighbour of $u$ in $H$ can serve as $y$.

For \partref{outside}, fix $b\notin C$. In a rotation replacing $uy$ by $ux$,
both $x,y$ lie in $C$. Hence $N_H(b)$ changes only if $u=b$, in which
case $x$ replaces $y$ and $f_C^H(b)$ is unchanged. If $x\in N_G(b)\cap C$,
choose $K\in\calR(F,X)$ with $x$ free. By \partref{pivot}, $f_C^H(b)=f_C^K(b)\ge1$.

Suppose that $f_C^H(b)=1$ and \eqref{one} fails. There are at least two
free ends in $N_G(b)$. By \partref{pivot}, they all lie on the path $P$ of
$H$ through $b$. Since $f_C^H(b)=1$, $P$ has an edge. Both ends of $P$
are therefore distinct, free and adjacent to $b$ in $G$, so $b$ is internal
on $P$. Starting each time from $H$, rotate about $b$ from each end of $P$.
Each neighbour of $b$ on $P$ is free in one of the resulting forests,
contrary to $f_C^H(b)=1$.
\end{proof}

To specify the vertices outside $C$ to which we apply \eqref{one}, we call $Y$
\emph{admissible} for $(F,X)$ if
\begin{equation}\label{adm}
 C\subseteq Y\subseteq V(G),\qquad
 f_C^F(b)=1\quad\text{for every }b\in Y\setminus C.
\end{equation}
Lemma~\ref{boundary}\partref{outside} gives $f_C^H(b)=1$ for every $b\in Y\setminus C$
and every $H\in\calR(F,X)$.

\section{Fixing the free ends in a closed neighbourhood}\label{sec:cuts}

For $v\in C$, we want to make all of $N_G[v]$ unreachable. Fixing one end
at $v$ may fail. Let $G_0$ be the complete graph on $\{v,a,b,w\}$
minus $vw$. On the spanning path $vabw$, fix the end at $v$ and rotate
from $w$ about $a$. Replacing $ab$ by $aw$ gives $vawb$, whose free end
$b$ is adjacent to $v$ in $G_0$. We therefore maximise the number of free ends in $N_G[v]$ before fixing them.

\begin{lemma}\label{loss}
Let $v\in C$. Among all $H\in\calR(F,X)$ with $r_X^H(v)>0$, choose
one maximising
\begin{equation}\label{choice}
 t=\sum_{x\in N_G[v]} r_X^H(x).
\end{equation}
Let $X'$ be obtained by fixing all $t$ free ends in $N_G[v]$. Thus $X'(x)=2-d_H(x)$ for
$x\in N_G[v]$ and $X'(x)=X(x)$ otherwise. Let $C'=C(H,X')$ and $S=C\setminus C'$. Then
\begin{align}
 &1\le t\le\min\{2,\ell\}\quad\text{and}\quad N_G[v]\cap C'=\varnothing,\label{lost}\\
 &e_H(S,\bar Y)+t\,|N_G[v]\cap Y|\le2|S|
 \quad\text{for every $Y$ admissible for $(F,X)$.}\label{cutF}
\end{align}
Let $P$ be the path of $H$ through $v$. If $t=2$, then $X'$ fixes both ends of $P$,
$V(P)\subseteq C$ and $G[V(P)]$ has a spanning path ending at any prescribed vertex of $P$.
\end{lemma}

\begin{proof}
Since $v\in C$, the choice in \eqref{choice} is possible. Let $P$ be
the path of $H$ containing $v$. As $v$ is an end of $P$, no end of
another path of $H$ is adjacent to $v$ in $G$. Thus \eqref{choice}
counts at least one and at most two of the $\ell$ free ends.

To prove \eqref{lost}, take any $K\in\calR(H,X')$. We may compare $K$
with $H$ in \eqref{choice}. Indeed, $X\subseteq X'\subseteq\End(H)$ implies
$K\in\calR(F,X)$, and \eqref{identity} gives
$r_X^K(v)\ge X'(v)-X(v)=r_X^H(v)>0$. Since $X'-X$ consists of $t$ ends
in $N_G[v]$, the choice of $H$ gives
\[
 t+\sum_{x\in N_G[v]}r_{X'}^K(x)
 =\sum_{x\in N_G[v]}r_X^K(x)\le t.
\]
Thus no vertex of $N_G[v]$ is free in any such $K$ with $X'$ fixed.

For \eqref{cutF} we first need $V(P)\subseteq C$ when $t=2$.
In this case both ends of $P$ are free under $X$ and fixed under $X'$.
If $P$ has at most two vertices, each is already an end. Otherwise write
$P=p_1\ldots p_k$ with $p_1=v$. By \eqref{choice}, $p_k\in N_G(v)$, so
$D=P+p_kp_1$ is a cycle. Keep only $X$ fixed. Since $X(p_i)=0$ for all $i$,
both ends of $D-p_ip_{i+1}$ are free, with indices taken modulo $k$.
Deleting $p_{i-1}p_i$ isolates $p_i$, so we may add $p_ip_{i+1}$ to obtain
$D-p_{i-1}p_i$. Starting with $P=D-p_kp_1$, these rotations give every
$D-e$, $e\in E(D)$, leaving the other paths of $H$ unchanged.
Thus each vertex of $P$ can be made a free end and $V(P)\subseteq C$.

To prove \eqref{cutF}, let $Y$ be admissible for $(F,X)$ and $Z=Y\setminus C$. Since
$\bar C=\bar Y\mathbin{\dot\cup}Z$, we have $e_H(S,\bar Y)=e_H(S,\bar C)-e_H(S,Z)$.
Counting these last two terms at $S$ and $Z$, respectively, gives
\begin{equation}\label{local}
 2|S|-e_H(S,\bar Y)
 =\sum_{u\in S}\bigl(2-f_{\bar C}^H(u)\bigr)
  +\sum_{b\in Z} f_S^H(b).
\end{equation}
All terms are nonnegative since $d_H(u)\le2$. By \eqref{lost},
$N_G[v]\cap Y\subseteq S\mathbin{\dot\cup}Z$. It suffices to show that
the summand in \eqref{local} for each vertex of $N_G[v]\cap Y$ is at least $t$.

Let $u\in N_G[v]\cap S$. If $u=v$, then $d_H(u)\le1$. Otherwise
$f_C^H(u)\ge1$ by Lemma~\ref{boundary}\partref{pivot} applied to $x=v$.
Thus $f_{\bar C}^H(u)\le1$. When $t=2$, we claim that $f_{\bar C}^H(u)=0$.
Indeed, if $u\in V(P)$ then $N_H(u)\subseteq V(P)\subseteq C$.
Otherwise both neighbours of $u$ in $H$ lie in $C$ by
Lemma~\ref{boundary}\partref{pivot}. Hence $2-f_{\bar C}^H(u)\ge t$.

Let $b\in N_G[v]\cap Z$. Since $b\ne v$ and $f_C^H(b)=1$,
Lemma~\ref{boundary}\partref{pivot} gives $b\in V(P)$. Thus $t=1$,
as otherwise $b\in V(P)\subseteq C$. Hence $X'-X=\{v\}$.
To show that the unique vertex of $N_H(b)\cap C$ lies in $S$,
take any $K\in\calR(H,X')$. Since $K\in\calR(F,X)$ and $b\in Y\setminus C$,
Lemma~\ref{boundary}\partref{outside} gives $f_C^K(b)=1$. By \eqref{identity}
and \eqref{one} for $(F,X)$, as $v\in N_G(b)$,
\begin{equation}\label{noZ}
 1+\sum_{x\in N_G(b)}r_{X'}^K(x)
 =\sum_{x\in N_G(b)}r_X^K(x)\le1.
\end{equation}
Thus $N_G(b)\cap C'=\varnothing$, so $f_S^H(b)=1=t$. Summing over
$N_G[v]\cap Y$ in \eqref{local} proves \eqref{cutF}.
\end{proof}

\section{A boundary sum and the proof of Theorem~\ref{reach}}\label{sec:proof}

Let $G,F,X,\ell$ be as in Theorem~\ref{reach} and let $C=C(F,X)$.
We must prove $|C|\ge(d+1)\ell/2$. If $d=0$, at least $\ell/2$ vertices are free in $F$, since
each has at most two ends. Assume that $d\ge1$ and let
$q=d/2$. It suffices to prove that $s=|C|-q\ell$ satisfies $ds\ge q\ell$.

Motivated by the double count of Christoph et al.~\cite[Lemma~2.6]{CD},
we assign weight $q$ to each edge of $H\in\calR(F,X)$.
The two edges at an internal vertex of a path
of $H$ then have total weight $d$. For disjoint $A,B\subseteq V(G)$, the
\emph{boundary sum} is the total weight of the edges of $H$ joining $A$
to $B$ less the number of edges of $G$ joining the same sets. Thus
\begin{equation}\label{omega}
 \Phi_H(A,B)=q e_H(A,B)-e_G(A,B)
 =\sum_{b\in B}\bigl(q f_A^H(b)-d_A(b)\bigr).
\end{equation}
For $B\subseteq\bar C$, Lemma~\ref{boundary}\partref{outside} gives
$\Phi_H(C,B)=\Phi_F(C,B)$. For $b\in B$, if $f_C^H(b)=0$ then $d_C(b)=0$
by the same lemma. If $f_C^H(b)=2$, then $2q-d_C(b)=d_{\bar C}(b)$.
Thus whenever $f_C^H(b)\ne1$ for every $b\in B$,
\begin{equation}\label{psi}
 \Phi_H(C,B)=\sum_{\substack{b\in B\\ f_C^H(b)=2}}d_{\bar C}(b)\ge0.
\end{equation}
In particular, for the largest admissible set $Y_0(F,X)$, \eqref{adm}
and \eqref{psi} give
\begin{equation}\label{full}
 Y_0(F,X)=C\cup\{b\in\bar C:f_C^F(b)=1\},
 \qquad \Phi_F(C,\overline{Y_0(F,X)})\ge0.
\end{equation}
For an admissible $Y$, let $a=a(C,Y)=\max_{x\in C}d_Y(x)$, with $a=0$
if $C=\varnothing$. Our aim is to prove by induction on $\ell$ that
$\Phi_F(C,\bar Y)+q\ell\le as$ for every such $Y$. Taking $Y=Y_0(F,X)$
will then give $ds\ge q\ell$ by \eqref{full} and $a\le d$.

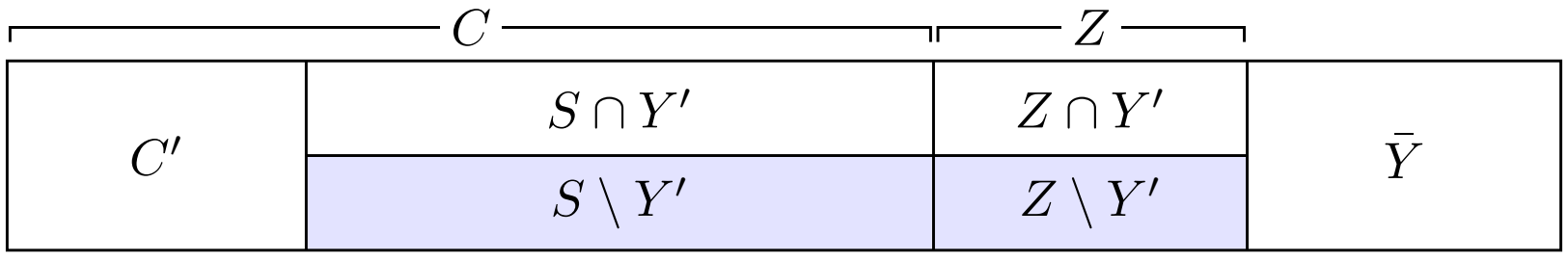
\begin{figure}[ht]
\centering
\begin{tikzpicture}[x=1cm,y=1cm,line width=.55pt,every node/.style={font=\small}]
\fill[blue!11] (2.05,0) rectangle (6.35,.65);
\fill[blue!11] (6.35,0) rectangle (8.50,.65);
\draw (0,0) rectangle (10.65,1.30);
\draw (2.05,0)--(2.05,1.30) (6.35,0)--(6.35,1.30) (8.50,0)--(8.50,1.30);
\draw (2.05,.65)--(8.50,.65);
\node at (1.025,.65) {$C'$};
\node at (4.20,.975) {$S\cap Y'$};
\node at (4.20,.325) {$S\setminus Y'$};
\node at (7.425,.975) {$Z\cap Y'$};
\node at (7.425,.325) {$Z\setminus Y'$};
\node at (9.575,.65) {$\bar Y$};
\draw (.02,1.43)--(.02,1.53)--(6.33,1.53)--(6.33,1.43);
\draw (6.38,1.43)--(6.38,1.53)--(8.48,1.53)--(8.48,1.43);
\node[fill=white,inner sep=2pt] at (3.18,1.53) {$C$};
\node[fill=white,inner sep=2pt] at (7.43,1.53) {$Z$};
\end{tikzpicture}
\caption{Here $Y=C'\mathbin{\dot\cup}S\mathbin{\dot\cup}Z$, where $S=C\setminus C'$ and $Z=Y\setminus C$.
The shaded regions form $Y\setminus Y'$, so
$\overline{Y'}=\bar Y\mathbin{\dot\cup}(Y\setminus Y')$.}
\label{fig:sets}
\end{figure}

Fix any admissible $Y$ and suppose that $\ell>0$. Then $C\ne\varnothing$.
Choose $v\in C$ with $d_Y(v)=a$, then
$H$ as in Lemma~\ref{loss} at $v$. With $t,X',C',S$ as in that lemma,
let $\ell'=2\mu(G)-|X'|=\ell-t$ and $s'=|C'|-q\ell'$.
To use induction we need a subset of $Y$ admissible for $(H,X')$.
Since $C'\subseteq C\subseteq Y$, the largest such subset is
\begin{equation}\label{update}
 Y'=Y\cap Y_0(H,X')
    =C'\cup\{b\in Y\setminus C':f_{C'}^H(b)=1\}.
\end{equation}
Let $a'=a(C',Y')$. Since $d_{Y'}(x)\le d_Y(x)\le a$ for each $x\in C'$,
$a'\le a$. Let $Z=Y\setminus C$ (Figure~\ref{fig:sets}).

\begin{lemma}\label{step}
Suppose that $\ell>0$ and $Y$ is admissible for $(F,X)$.
Choose $v\in C$ with $d_Y(v)=a$, then $H$ as in Lemma~\ref{loss} at $v$.
Let $Y'$ be as in \eqref{update}. Then
\begin{equation}\label{bound}
 \Phi_F(C,\bar Y)+q\ell\le\Phi_H(C',\overline{Y'})+q\ell'+a(s-s').
\end{equation}
\end{lemma}

\begin{proof}
Since $\ell-\ell'=t$, we must bound the difference of the boundary sums
in \eqref{bound} by $a(s-s')-qt$. We first express both sums in terms of $H$.
Since $\bar Y\subseteq\bar C$, Lemma~\ref{boundary}\partref{outside} gives
$\Phi_F(C,\bar Y)=\Phi_H(C,\bar Y)$. By \eqref{omega}, the decompositions
$C=C'\mathbin{\dot\cup}S$ and $\overline{Y'}=\bar Y\mathbin{\dot\cup}(Y\setminus Y')$
in Figure~\ref{fig:sets} give a common term $\Phi_H(C',\bar Y)$.
Cancelling it gives
\begin{equation}\label{account}
 \Phi_F(C,\bar Y)-\Phi_H(C',\overline{Y'})
 =\Phi_H(S,\bar Y)-\Phi_H(C',Y\setminus Y').
\end{equation}
By \eqref{update}, every $b\in Y\setminus Y'$ lies outside $C'$ with
$f_{C'}^H(b)\in\{0,2\}$. Thus \eqref{psi} for $(H,X')$ with $B=Y\setminus Y'$
gives $\Phi_H(C',Y\setminus Y')\ge0$. It remains to show that
$\Phi_H(S,\bar Y)\le a(s-s')-qt$.

Let $m=|S|$. As $v\in Y$ and $d_Y(v)=a$, we have $|N_G[v]\cap Y|=a+1$.
By \eqref{cutF}, $e_H(S,\bar Y)\le2m-t(a+1)$. Since $S\subseteq C$,
$d_Y(u)\le a$ for each $u\in S$. Hence
\begin{equation}\label{cutG}
 e_G(S,\bar Y)=\sum_{u\in S}(d-d_Y(u))\ge m(d-a).
\end{equation}
Since $2q=d$ and $s-s'=|C|-|C'|-q(\ell-\ell')=m-qt$, these estimates give
\[
 \Phi_H(S,\bar Y)\le q\bigl(2m-t(a+1)\bigr)-m(d-a)
 =a(m-qt)-qt=a(s-s')-qt.
\]
Substituting in \eqref{account} proves \eqref{bound}.
\end{proof}

\begin{theoremproof}{reach}
We prove the following two inequalities simultaneously by induction
on $\ell$ for all minimum linear forests $F$ and all $X\subseteq\End(F)$.
\begin{align}
 s&\ge\ell/2,\label{first}\\
 \Phi_F(C,\bar Y)+q\ell&\le a(C,Y)s
 \qquad\text{for every admissible }Y.\label{second}
\end{align}
By the definition of $s$, \eqref{first} is the desired bound.
If $\ell=0$, then $C=\varnothing$ and $s=\Phi_F(C,\bar Y)=0$.
Suppose that $\ell>0$ and both bounds hold for all pairs with fewer free ends.

We first prove \eqref{second}. For an arbitrary admissible $Y$, choose
$v,H,X'$ as in Lemma~\ref{step}. The forest $H$ is minimum. We added $t$ free ends of $H$ to $X$, so $X'\subseteq\End(H)$ and
$|X'|=|X|+t$. By \eqref{lost}, $0\le\ell'=\ell-t<\ell$. Since $Y'$ in \eqref{update}
is admissible for $(H,X')$, the induction hypothesis applied to $(H,X')$ gives
$s'\ge\ell'/2$ and $\Phi_H(C',\overline{Y'})+q\ell'\le a's'$.
Hence Lemma~\ref{step} gives
\[
 \Phi_F(C,\bar Y)+q\ell\le a's'+a(s-s')=as-(a-a')s'\le as,
\]
where the last inequality uses $a'\le a$ and $s'\ge0$.

To deduce \eqref{first}, take $Y=Y_0(F,X)$ in \eqref{second}.
By \eqref{full}, $as\ge q\ell>0$. Thus $s>0$ and, since $a\le d$,
$ds\ge q\ell=d\ell/2$. Hence $s\ge\ell/2$.
\end{theoremproof}

\begin{theoremproof}{main}
Since $\mu(G)$ is an integer, it suffices to show $(d+1)\mu(G)\le n$.
Let $F$ be a minimum linear forest of $G$. With $X=\varnothing$ we have
$\ell=2\mu(G)$, so Theorem~\ref{reach} gives $(d+1)\mu(G)\le |C(F,X)|\le n$.
\end{theoremproof}

\section{Equality in the path partition bound}\label{sec:equality}

\begin{proof}[Proof of Corollary~\ref{equality}]
If each component of $G$ is a $K_{d+1}$, one path per component is
necessary and sufficient. Hence $\mu(G)=n/(d+1)$.

Conversely, suppose that $(d+1)\mu(G)=n$. If $d=0$, each component is a vertex. Assume that $d\ge1$.
Fix $v\in V(G)$. It suffices to show that $G[N_G[v]]$ is complete,
for then each vertex of $N_G[v]$ has all $d$ neighbours there and $G[N_G[v]]$
is a component.

Let $F$ be a minimum linear forest of $G$, $X=\varnothing$ and
$\ell=2\mu(G)$. Since $(d+1)\ell/2=n$, Theorem~\ref{reach} gives
$C=C(F,X)=V(G)$. Choose $H,t,X',C',S$ as in Lemma~\ref{loss} at $v$.
By \eqref{lost}, $N_G[v]\subseteq S$. Theorem~\ref{reach} applied to
$(H,X')$ with $\ell'=\ell-t$ gives
\[
 d+1\le |S|=n-|C'|\le(d+1)(\ell-\ell')/2=(d+1)t/2\le d+1.
\]
Thus $t=2$, $S=N_G[v]$ and $|C'|=(d+1)\ell'/2$. Let $P=p_1\ldots p_k$ be the path of $H$ with $p_1=v$. To show that
$G[S]$ is complete, we prove that $N_G[p]=S$ for every $p\in V(P)$
and then that $S=V(P)$.

First let $K$ be any minimum linear forest of $G$ containing $P$ as a
component. Suppose that some end $x$ of another path of $K$ is adjacent
in $G$ to $p\in V(P)$. Since $t=2$, Lemma~\ref{loss} gives a spanning
path of $G[V(P)]$ ending at $p$. Replacing $P$ by this path and adding
$px$ gives a partition into $\mu(G)-1$ paths, a contradiction.

In a sequence of rotations from $H$ with $X'$ fixed, both ends of $P$
are fixed. The first rotation changing $P$ would have to join a free end
of another path to $P$, which we have excluded. Thus $P$ is a component
of every $K\in\calR(H,X')$. Each $x\in C'$ is free on another path in some
such $K$. Hence $N_G[p]\subseteq S$ for all $p\in V(P)$, with equality
since $|N_G[p]|=d+1=|S|$.

It remains to show that $U=S\setminus V(P)$ is empty. We have
$s'=|C'|-q\ell'=\ell'/2$. Since $C'$ is admissible for $(H,X')$ by \eqref{adm},
\eqref{second} gives $\Phi_H(C',S)\le a(C',C')s'-q\ell'\le d\ell'/2-q\ell'=0$.

Each $u\in U$ is adjacent in $G$ to every vertex of $P$, so $u$ is
internal on another path of $H$. If an edge $uu'$ of that path has
$u'\in U$, replacing $uu'$ by $up_1\ldots p_ku'$ joins the two paths,
contrary to minimality. Thus $f_{C'}^H(u)=2$ and $d_{C'}(u)\le d-|V(P)|$ for every
$u\in U$. As no edge of $G$ joins $P$ to $C'$, \eqref{omega} gives
\[
 0\ge\Phi_H(C',S)=q\cdot 2|U|-e_G(C',S)
 \ge d|U|-(d-|V(P)|)|U|=|V(P)|\,|U|.
\]
Thus $U=\varnothing$ and $N_G[p]=S$ for every $p\in S$, so $G[S]$ is complete.
\end{proof}

\smallskip
\noindent\textbf{Use of generative AI.}
ChatGPT helped develop the closed neighbourhood argument and boundary
count, check proofs and examples, edit the text and draw the figures.

\end{document}